%% file: arxiv.tex
\documentclass{article}

\usepackage[margin=1in]{geometry} 

\usepackage[T1]{fontenc}

\usepackage{amsthm,amsmath,amssymb,mathtools}
\usepackage[authoryear,round]{natbib} 
\usepackage[hang,small,bf]{caption}
\usepackage{graphicx}

\usepackage{hyperref}
\hypersetup{
    colorlinks,%
    citecolor=blue,%
    filecolor=black,%
    linkcolor=blue,%
    urlcolor=black
}

\usepackage{cleveref}

\input{stat-macros}

\usepackage[blocks, affil-it]{authblk}

\begin{document}

\title{A local knockoff filter for controlling\\the boundary false discovery rate}

\author{Jake A. Soloff}
\affil{Department of Statistics, University of Michigan} 
\date{}

\maketitle

\begin{abstract}
    \input{src/abstract.tex}
\end{abstract}

\input{src/intro}

\input{src/preliminaries}

\input{src/main}

\input{src/ebayes}

\input{src/simulations}

\input{src/discussion}

\section*{Acknowledgements}

\input{src/acks}

\bibliographystyle{plainnat}
\bibliography{JS}

\end{document}

%% file: stat-macros.tex
\newcommand{\III}[1]{{\left\vert\kern-0.25ex\left\vert\kern-0.25ex\left\vert #1 
    \right\vert\kern-0.25ex\right\vert\kern-0.25ex\right\vert}}

\newcommand{\sign}{\textrm{sign}}

\theoremstyle{plain}
\newtheorem{theorem}{Theorem}
\newtheorem{property}{Property}
\crefname{property}{Property}{Properties}
\Crefname{property}{Property}{Properties}

\newtheorem{lemma}[theorem]{Lemma}

\theoremstyle{definition}
\newtheorem{remark}[theorem]{Remark}

\makeatletter
\providecommand*{\diff}%
	{\@ifnextchar^{\DIfF}{\DIfF^{}}}
\def\DIfF^#1{%
	\mathop{\mathrm{\mathstrut d}}%
		\nolimits^{#1}\gobblespace}
\def\gobblespace{%
	\futurelet\diffarg\opspace}
\def\opspace{%
	\let\DiffSpace\!%
	\ifx\diffarg(%
		\let\DiffSpace\relax
	\else
		\ifx\diffarg[%
			\let\DiffSpace\relax
	\else
		\ifx\diffarg\{%
			\let\DiffSpace\relax
		\fi\fi\fi\DiffSpace}

\newcommand{\indep}{\perp \! \! \! \perp}

\def\argmin{\mathop{\rm argmin}}

%% file: src/abstract.tex
Knockoffs is a versatile framework originally designed for controlling the false discovery rate (FDR) in variable selection problems. This paper introduces a \emph{local knockoff filter} in the same framework, which controls instead the boundary false discovery rate (bFDR), the probability that the least extreme selected variable is null. As opposed to FDR control, which allows weak selections to ``piggyback'' on stronger ones, bFDR control directly limits the risk of a false discovery at the decision boundary. 
Like the standard knockoff filter, the local filter relies only on the symmetry of the null $W$-statistics, preserving flexibility in constructing knockoff variables and in choosing feature importance statistics.
In particular, the local filter is compatible with both the fixed-$X$ and model-$X$ knockoff settings.
Numerical experiments demonstrate that the local knockoff filter avoids gratuitous false discoveries and sometimes exhibits superior average-case operating characteristics to the standard filter.

%% file: src/intro.tex
\section{Introduction}
\label{sec:intro}

\subsection{The prospector's fallacy}
\label{sec:prospector}
\textit{A prospector spends a long day panning for gold. 
Her filtering process inevitably retains some mud and worthless minerals, which later must be painstakingly removed before selling her haul.
Still, she has had a successful day:
by her estimate, only $5\%$ of what she collected is worthless material, comfortably below her $10\%$ limit. 
Having searched the most promising spots, she figures she could add a considerable amount of mud without exceeding her limit.
There might even be a few flecks of gold in it!
So, she scoops up a large handful of mud, heedlessly dumps it into her pan, and leaves satisfied, having exhausted her error budget.}

The prospector's fallacy---that a guarantee on average quality justifies decisions of poor marginal quality---mirrors a fundamental weakness of false discovery rate (FDR) control in multiple hypothesis testing. 
The prospector's final scoop of mud is no more valuable because it sits atop a pile of gold. 
Similarly, a scientific discovery with weak evidence is no more credible because it is reported alongside many strong findings.
Yet FDR \citep{seeger1968note,benjamini1995controlling} measures reliability collectively, allowing strong evidence for some discoveries to compensate for weak evidence for others.
Related concerns about FDR include the ``problem of cheating'' \citep{finner2001false}, FDR's failure to control the reliability of discoveries near the decision boundary \citep{glonek2003discussion,efron2004large-scale}, the idea of ``piggybacking,'' originally described in online multiple testing \citep{ramdas2017online}, and the miscalibration of the $q$-value as a probabilistic forecast of whether the null hypothesis is true \citep{xiang2026frequentist, wadekar2026calibration}.

\subsection{A solution for knockoffs} In large-scale variable selection, the distinction between average and marginal reliability matters in part because selected variables often become candidates for costly follow-up investigations.
Knockoffs offer a powerful approach to variable selection, providing finite-sample FDR control in fixed-design linear models \citep{barber2015controlling} and in the model-$X$ framework \citep{candes2018panning}. But by targeting FDR, the knockoff filter suffers from the prospector's fallacy. In HIV drug-resistance data, for example, \citet{xiang2026estimating} found  that the false discovery proportion (using treatment-selected mutation panels as a proxy for the ground truth) was substantially higher among the weakest third of knockoff selections than among the strongest third. For a scientist deciding which associations to investigate, the reliability of the weakest discoveries may matter more than the average reliability of the list.

In choosing a threshold, we can always ask whether the last variable selected is worth keeping, or whether we would be better off excluding it. 
Instead of averaging over all discoveries, the boundary false discovery rate (bFDR) focuses attention on the \emph{last variable} selected: it is the probability that the least extreme selected variable is null \citep{xiang2026frequentist}. 
The support-line (SL) procedure controls bFDR in multiple testing settings based on independent $p$-values that are uniform under the null \citep{soloff2024edge}. 
Whether finite-sample bFDR control is possible in the knockoffs setting has remained an important open problem.

This paper introduces the \emph{Offset Support Line} (OSL) procedure, a bFDR-controlling ordered multiple testing procedure designed for use within the knockoffs framework.
{The OSL procedure enters only at the final stage of the standard workflow, replacing the knockoff filter of Barber and Cand\`es (also known as Selective-SeqStep+) without changing or limiting how knockoff variables or $W$-statistics are constructed. 
Thus, its finite-sample guarantee holds under the usual properties of knockoff $W$-statistics, and, in particular, it applies to both fixed-$X$ and model-$X$ knockoff constructions.} The procedure is closely related to the Support Line (SL) procedure \citep{soloff2024edge}, with two important adaptations. First, OSL uses negative knockoff statistics as a control sample in lieu of a known null distribution. Second, OSL randomly offsets the support line to account for the discreteness of the knockoff signs. The result is a knockoff filter that preserves the original framework's flexibility while guaranteeing the marginal reliability of the least extreme variable.

\subsection{Outline of the paper} 

The rest of the paper is organized as follows:
\begin{itemize}
    \item \Cref{sec:preliminaries} briefly reviews the knockoffs framework and the boundary FDR. 
    \item \Cref{sec:main} introduces the proposed selection rule and its theoretical guarantees in the knockoffs model. 
    \item \Cref{sec:EB} gives an analogous empirical Bayes guarantee for the OSL procedure under a stylized i.i.d. model on the knockoff statistics.
    \item \Cref{sec:experiments} presents results on a simulation study and a real-data analysis. 
    \item \Cref{sec:discussion} briefly concludes.
\end{itemize}

%% file: src/preliminaries.tex
\section{Preliminaries}\label{sec:preliminaries}

\subsection{Knockoff constructions and $W$-statistics} 

Consider a variable selection problem with predictors $X_1,\ldots,X_p$ and response $Y$. 
Write $[p]=\{1,\ldots,p\}$ and let $\mathcal{H}_0\subseteq [p]$ be the set of true null variables. 
In the model-$X$ framework, for example, the null hypothesis for variable $j$ is 
\[H_{0,j} : X_j\indep Y\mid (X_k)_{k\ne j}.\]
Knockoff methods \citep{barber2015controlling,candes2018panning} approach variable selection by constructing artificial copies of the predictors that serve as negative controls. 
For each predictor~$X_j$, a knockoff variable~$\tilde{X}_j$ is constructed to mimic the dependence structure of the original predictors without using information from the response~$Y$. 
The original predictors and their knockoffs are then used together with the response $Y$ to compute contrast statistics $W=(W_1, \ldots, W_p)$, measuring the relative importance of each predictor over its knockoff. 
Positive values favor the original predictors and negative values favor their knockoffs.  
The signs of $W$ thus encode a classification of each original predictor against its knockoff.
One of several ingenious ideas underlying the knockoffs framework of \citet{barber2015controlling} is to substitute this surrogate sign-classification problem for the hypothesis testing problem.

The knockoffs framework affords practitioners with considerable flexibility in both the construction of the knockoff variables and in the choice of $W$-statistics, accommodating a wide range of modeling assumptions and predictive methods.
The key to using the $W$-statistics for statistical inference is a fundamental symmetry property, sometimes called the \emph{coin-flip property} \citep{ren2023derandomizing,li2024simultaneous}. Among the null variables $j\in \mathcal{H}_0$, the signs of the nonzero $W_j$ behave as independent fair coin flips, even conditional on the magnitudes of the $W$-statistics as well as the signs of nonnull statistics. This property can be succinctly formalized as follows \citep[][Lemma~1]{barber2015controlling}.

\begin{property}[Coin-flip property]\label{prop-symmetry} Let $\varepsilon \in \{\pm1\}^p$ be a sign-sequence, independent of~$W$, such that $\varepsilon_j = +1$ for all nonnull $j\not\in \mathcal{H}_0$ and $\varepsilon_j \stackrel{\text{i.i.d.}}{\sim} \mathrm{Rademacher}$ for all null $j\in \mathcal{H}_0$. Then 
    \begin{align}
        W \stackrel{d}{=} \varepsilon \odot W,
    \end{align}
where $\varepsilon \odot W := (\varepsilon_1\cdot W_1,\ldots,\varepsilon_p\cdot W_p)$ denotes pointwise multiplication.
\end{property}

The remainder of the paper takes as given valid knockoff statistics $W=(W_1,\ldots,W_p)$ satisfying the coin-flip property and focuses on selecting variables based on these statistics. 
By relying only on the coin-flip property, the proposed selection rule preserves the flexibility of the knockoffs framework in constructing knockoff variables and choosing $W$-statistics, and applies to both fixed-$X$ and model-$X$ knockoffs. 

\subsection{The standard knockoff filter} The magnitudes of the knockoff statistics determine a data-dependent ordering of the hypotheses, with larger magnitudes $|W_j|$ being viewed as stronger evidence against the null.
Both the standard knockoff filter and the procedure proposed in \Cref{sec:main} choose a data-dependent cutoff rank~$K$ in this ordered list, rejecting the null hypotheses corresponding to the positive $W$-statistics up to that rank.

The following notation is useful to describe both procedures. Let $\sigma$ denote the permutation of $[p]$ that orders the $W$-statistics in decreasing absolute value, breaking ties by increasing index,\footnote{That is, whenever $|W_{\sigma(k)}| = |W_{\sigma(k+1)}|$, we require $\sigma(k)<\sigma(k+1)$.} i.e. \[|W_{\sigma(1)}| \ge|W_{\sigma(2)}|\ge \cdots\ge|W_{\sigma(p)}|.\]
Then let 
\[
S_k = \sign(W_{\sigma(k)})
\]
denote the signs of the ordered $W$ statistics. Among the top-$k$ statistics, count the positive and nonpositive $W$-statistics, respectively:
\[
P_k = \sum_{r=1}^k 1\{S_r=+1\},\qquad N_k = k-P_k,
\]
with $P_0 = N_0 = 0$. The rejection set is thus of the form
\[
\mathcal{R}(k) = \{\sigma(r) : 1\le r\le k, S_r=+1\},
\]
for some $0\le k\le p$, where $\mathcal{R}(k) = \varnothing$. The index $k$ is the cutoff rank, $\omega = |W_{\sigma(k)}|$ is the cutoff, and $P_k = |\mathcal{R}(k)|$ is the number of rejections. When $\mathcal{R}(k) = \varnothing$, set $\omega = +\infty$ by convention. 

The standard knockoff+ filter of \citet{barber2015controlling}, also known as the Barber--Cand\`es (BC) procedure or Selective SeqStep+, exploits the coin-flip symmetry by comparing the numbers of large positive and negative $W_j$ statistics to estimate the false discovery proportion above a given threshold. 
The procedure uses $\frac{1+N_k}{P_k}$ to estimate the false discovery proportion among the first $P_k$ positive statistics, and uses this running estimate to choose a cutoff rank
\begin{align}
\label{def:BC-procedure}
    K_q^{\mathrm{BC}} = \max\left\{k \in [p]: 1+N_k\le q P_k\right\},
\end{align}
with $\max\varnothing = 0$. 
The procedure rejects $\mathcal{R}^{\mathrm{BC}}_q = \mathcal{R}(K_q^{\mathrm{BC}})$.
\citet{barber2015controlling} show that this rule controls the false discovery rate under \Cref{prop-symmetry}:
\[
\mathrm{FDR}(\mathcal{R}^{\mathrm{BC}}_q) = \mathbb{E}\left[\frac{|\mathcal{R}^{\mathrm{BC}}_q\cap \mathcal{H}_0|}{|\mathcal{R}^{\mathrm{BC}}_q|\lor 1}\right] \le q.
\]

\subsection{Boundary false discovery rate}

As discussed in \Cref{sec:intro}, a low FDR can conceal a much higher error probability among discoveries near the selection threshold.
This risk of borderline discoveries matters more than the overall FDR when deciding how far to extend the rejection set. 
The boundary false discovery rate (bFDR) directly quantifies the rate at which a multiple testing procedure makes errors at the boundary.

Consider a selection rule that chooses a cutoff rank $K\in \{0,\ldots,p\}$, with $S_K=+1$ whenever $K > 0$.
The least extreme selected variable, called the \emph{boundary variable}, has index $\sigma(K)$.
The bFDR is defined as the probability that this boundary selection is null:
\begin{align}
    \mathrm{bFDR}(\mathcal{R}(K)) = \mathbb{P}\{K > 0, \sigma(K)\in \mathcal{H}_0\}.
\end{align}
The condition $K>0$ ensures that an empty rejection set incurs no boundary error. Under the global null $\mathcal{H}_0 = [p]$, bFDR and FDR both reduce to family-wise error rate, the probability of making any rejections.

Although bFDR concerns the probability that a selected variable is null, it is a purely frequentist error criterion. 
The set of true nulls $\mathcal{H}_0$ is fixed, while the cutoff rank $K$ and the identity of the boundary variable vary across repeated realizations of the data (and any auxiliary randomization). 
Thus, bFDR measures how often a null variable is selected at the decision boundary, rather than the posterior probability that the selected variable is null. 
In \Cref{sec:EB}, we relate these two notions of reliability in an empirical Bayes model.

%% file: src/main.tex
\section{The offset support line (OSL) procedure}
\label{sec:main}

\subsection{The selection rule} 

Fix a target level $\ell \in (0,1)$ for $\mathrm{bFDR}$ control. 
As before, let $N_k$ (and $P_k$) denote the number of nonpositive (and positive, respectively) signs among the top-$k$ $W$-statistics in absolute value. 
Recall that the BC procedure uses $(1+N_k)/P_k$ to estimate the false discovery proportion (FDP) among the first $P_k$ positive statistics, taking the largest cutoff rank for which this estimate does not exceed~$q$.
To instead assess whether the rejection set is worth \emph{extending} from rank $g$ to rank $k$, consider the quality of the additional selections. 
The FDP on this interval can similarly be estimated by 
\[
\frac{N_k-N_g}{P_k-P_g}.
\]
This estimate of the interval FDP exceeds $\ell$ precisely when $N_k-\ell P_k > N_g-\ell P_g$. 
Now, define 
\begin{align}\label{eq:Zk-def}
    Z_0 = 0, \qquad Z_k = N_k - \ell P_k, \qquad \varphi = \min_{0\le k\le p}Z_k.
\end{align}
At a minimizer of $(Z_k)_{k=0}^p$, extending the rejection set adds variables with an estimated false discovery proportion of at least~$\ell$. 
Conversely, shrinking the rejection set discards variables with an  estimated false discovery proportion of at most~$\ell$. 
Minimizing $(Z_k)$ thus prevents strong evidence for earlier selections to compensate for weak evidence for later ones.
However, taking the minimizer as the cutoff rank does not ensure bFDR control (see \Cref{rmk:randomization} below for a counterexample). 

The proposed procedure instead takes a near minimizer within some randomized tolerance. 
Sample $U\sim \mathrm{Unif}(0,1)$ and take the smallest cutoff rank $k$ such that $Z_k$ is within $U$ of the minimum $\varphi$:
\begin{align}\label{eq:osl-def}
    K_\ell(S, U) &= \min\{0\le k \le p: Z_k \le \varphi + U\},
\end{align}
with $K_\ell$ as shorthand, suppressing the dependence on the signs $S$ and random offset $U$. The offset support line (OSL) procedure rejects $\mathcal{R}_\ell^{\mathrm{OSL}} = \mathcal{R}(K_\ell)$. 
Since $Z_k$ only decreases at positive statistics, we have $S_{K_\ell} =+1$ whenever $K_\ell > 0$.

\begin{figure}[t]
    \centering
    \includegraphics{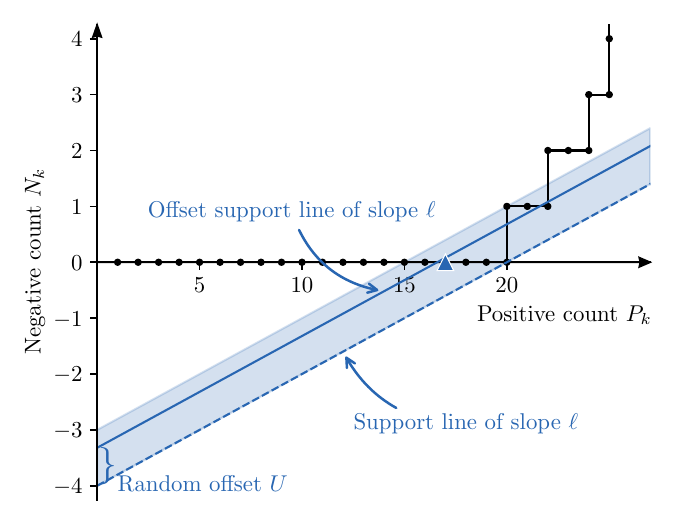}
    \caption{\textit{Illustration of the Offset Support Line (OSL) procedure.} The black lattice path traces the cumulative counts $(P_k,N_k)$, with each positive statistic corresponding to a rightward step and each negative statistic to an upward step. The dashed blue line is the support line of slope $\ell$, while the solid blue line is its upward translation by a random offset $U\sim \mathrm{Unif}(0,1)$. The shaded region illustrates the range of possible offsets. The blue triangle marks $(P_{K_\ell},N_{K_\ell})$, where $K_\ell$ is the first index at which the lattice path lies on or below the offset support line. OSL selects the positive $W$-statistics among the first $K_\ell$ steps.}
    \label{fig:geometry}
\end{figure}

\Cref{fig:geometry} explains the name of the procedure. The line $P\mapsto \ell P + \varphi$ is the support line of slope $\ell$ to the lattice path $(P_k, N_k)_{k=0,\ldots,p}$ (the dashed line in the figure). 
The OSL procedure shifts this line up by a random offset $U\sim \mathrm{Unif}(0,1)$, and takes the first point on the lattice path lying on or below the offset support line. 
The offset is uniform over an interval of length one, the height of a single upward step of the lattice path.
As we show in \Cref{sec:bfdr-control}, this randomization yields finite-sample bFDR control.
In fact, no fixed offset $u\ge 0$, even one depending on~$\ell$, controls the bFDR in general.

\begin{remark}[Necessity of randomizing the offset]\label[remark]{rmk:randomization}
    The randomization in the OSL procedure is necessary for bFDR control. 
To see this, fix $\ell \in (0, \frac{1}{2})$ and $u\ge 0$, and consider the deterministic version of OSL $S\mapsto K_\ell(S, u)$ that uses the fixed offset~$u$.
Let $p = \lfloor u/\ell\rfloor + 1$ and suppose $W_1 \sim \mathrm{Unif}([-2,-1]\cup[1,2])$ and $W_2,\ldots,W_p\sim \mathrm{Unif}([0,1])$. 
Since $W_1$ has the largest magnitude, the sign sequence~$S$ is $(\sign(W_1), +1,\ldots,+1),$ where $\sign(W_1)$ is a Rademacher variable. 
On the event $W_1 > 0$, the entire sign sequence is positive, and 
\[
Z_k = -k\ell, \qquad \phi = -p\ell.
\]
From the definition of the procedure in \cref{eq:osl-def},
\[
K_\ell(S, u) = \min\{0\le k \le p: (p-k)\ell \le u\}.
\]
By construction, $(p-1)\ell \le u < p\ell$, so $K_\ell(S, u) = 1$. In particular, the bFDR is at least $\frac{1}{2} > \ell$.
Thus, no deterministic offset of the support line controls bFDR in general, even if~$u$ can depend on~$\ell$.
\end{remark}

\subsection{Finite-sample bFDR control}
\label{sec:bfdr-control}

The main result is that OSL controls the bFDR at level~$\ell$ under the standard coin-flip property.

\begin{theorem}\label{thm:main}
    Fix $\ell\in (0,1)$. Under \Cref{prop-symmetry}, the OSL procedure satisfies
    \[\mathrm{bFDR}\left(\mathcal{R}_\ell^\mathrm{OSL}\right) = \mathbb{P}\left\{K_\ell > 0, \sigma(K_\ell) \in \mathcal{H}_0\right\} \le \ell.\]
\end{theorem}

Since the boundary discovery is unique, the bFDR is the total probability that any null is selected as the boundary discovery. 
Leveraging the coin-flip property, bFDR can be rewritten as the total probability that any null $j = \sigma(k)\in \mathcal{H}_0$ such that $S_k = -1$ is selected as the boundary discovery when its sign is flipped from $-1$ to $+1$.
The crux of the proof of \Cref{thm:main} is a stronger claim: the total probability that \emph{any} negative $S_k=-1$ is selected as the boundary discovery when it is flipped to $+1$ is at most $\ell$. 

To formalize the stronger claim, fix a sign sequence $s\in \{-1,+1\}^p$. Define the sign sequence that sets the $k$th entry to $+1$:
\[
s^{k\leftarrow+} := (s_1,\ldots,s_{k-1}, +1,s_{k+1},\ldots,s_p).
\]
The probability that $k$ is selected as the boundary discovery on this sign sequence is
\begin{align}
    \pi_{\ell, k}(s) := \mathbb{P}_U\left\{K_\ell(s^{k\leftarrow +}, U) = k\right\}.
\end{align}

\begin{lemma}\label[lemma]{lem:deterministic-lemma}
    For every $s\in \{-1, +1\}^p$ and $\ell\in (0,1)$, 
    \[
    \sum_{k : s_k = -1} \pi_{\ell, k}(s)\le \ell.
    \]
\end{lemma}

Given \Cref{lem:deterministic-lemma}, the proof of \Cref{thm:main} is straightforward.

\begin{proof}[Proof of \Cref{thm:main}] Since discarding zero-valued $W$-statistics does not change the rejection set of OSL, assume without loss of generality that all $W$-statistics are nonzero. Next, condition on 
\[\mathcal{G} = \sigma\left((|W_j|)_{j=1}^p, (W_j)_{j\not\in \mathcal{H}_0}\right).\]
Fix $k$ such that $\sigma(k)\in \mathcal{H}_0$. If $K_\ell > 0$, then since $K_\ell$ is the first time $Z_k \le \varphi + U$, we know $Z_{K_\ell} < Z_{K_\ell - 1}$, so $S_{K_\ell} = +1$. Furthermore, since $\pi_{\ell, k}$ does not depend on $S_k$, by \Cref{prop-symmetry},
\begin{align*}
    \mathbb{P}\{K_\ell=k \mid \mathcal{G}, S_{-k}\}
    &= \frac{1}{2}\pi_{\ell, k}(S) \\
    &= \mathbb{E}\left[1\{S_k = -1\}\pi_{\ell, k}(S)\mid \mathcal{G}, S_{-k}\right].
\end{align*}
Taking expectations and summing over the null ranks,
\begin{align*}
    \mathrm{bFDR} 
    &= \mathbb{E}\left[\sum_{k : \sigma(k)\in \mathcal{H}_0} 1\{S_k = -1\}\pi_{\ell, k}(S)\right] \\
    &\le \mathbb{E}\left[\sum_{k=1}^p 1\{S_k = -1\}\pi_{\ell, k}(S)\right] \le \ell,
\end{align*}
where the last inequality follows from \Cref{lem:deterministic-lemma}.
\end{proof}

The main idea for the proof of \Cref{lem:deterministic-lemma} is to construct a discrete potential $\left(\Pi_{\ell, k}(s)\right)_{k=0}^p$ whose first differences satisfy
\[
\Pi_{\ell, k}(s) - \Pi_{\ell, k-1}(s) =1\{s_k = -1\}\pi_{\ell, k}(s).
\]
The total probability $\sum_{k : s_k=-1}\pi_{\ell, k}(s)$ can then be expressed as a telescoping sum and simplified.

\begin{proof}[Proof of \Cref{lem:deterministic-lemma}]
    Write 
    \[
    z_k = \sum_{r=1}^k (1\{s_r=-1\} - \ell 1\{s_r=+1\}), 
    \]
    with $z_0 = 0$ and $\varphi = \min_{0\le j\le p}z_j$. Fix any $k$ such that $s_k=-1$. Flipping $s_k$ to $+1$ leaves the process $(z_0,\ldots, z_{p})$ unchanged before $k$ and subtracts $1+\ell$ from each $z_j$ for $j\ge k$.
    The minimum after flipping is
    \[
    \varphi^{(k\leftarrow +)} = \min\left\{\min_{0\le j < k}z_j, \min_{k\le j \le p} z_j - 1-\ell\right\}.
    \]
    Suppose $K_\ell(s^{k\leftarrow +}, U)=k$. The original minimizer of $(z_0,\ldots,z_p)$ must then occur before $k$, so $\varphi = \min_{0\le j < k}z_j$. Since $k$ is the first time $z_k\le \varphi^{(k\leftarrow +)}+U$, we have
    \[
    z_k-1-\ell \le \varphi^{(k\leftarrow +)}+U < \varphi.
    \]
    Since $U > 0$, we necessarily have that $\varphi^{(k\leftarrow +)} = \min_{k\le j \le p} z_j - 1-\ell$. Substituting this and using $z_{k-1}=z_k-1$ gives
    \[
    \qquad z_{k-1} \le \min_{k\le j \le p} z_j - 1+U < \varphi+\ell.
    \]
    Since $U\sim \mathrm{Unif}(0,1)$, the probability $\pi_{\ell, k}(s)$ is the Lebesgue measure of the set
    \[
    \left(\min_{k\le j \le p} z_j-1, \min_{k\le j \le p} z_j\right)\cap \left[z_{k-1}, \varphi+\ell\right). 
    \]
    Since $\min_{k\le j \le p} z_j-1 \le z_k - 1 = z_{k-1}$, the lower endpoint of the intersection must be $z_{k-1}$, and thus the    Lebesgue measure of this set is 
    \[
    \pi_{\ell, k}(s) = \left(\min\{\varphi+\ell, \min_{k\le j \le p} z_j\} - z_{k-1}\right)_+.
    \]
    Define a new sequence by $\Pi_{\ell,k} = \min\left\{\varphi + \ell, \min_{k\le j \le p} z_j\right\}$.
    For $s_k=-1$, we have
    \begin{align*}
        \Pi_{\ell, k} - \Pi_{\ell, k-1} 
        &= \min\left\{\varphi+\ell, \min_{k\le j \le p} z_j\right\} - \min\left\{\varphi+\ell, z_{k-1}\land\min_{k\le j \le p} z_j\right\} \\
        &= \left(\min\left\{\varphi + \ell, \min_{k\le j \le p} z_j\right\} -  z_{k-1}\land\min_{k\le j \le p} z_j\right)_+ \\
        &= \pi_{\ell, k}(s).
    \end{align*}
    For $s_k = +1$, we have $z_{k-1}> z_k\ge \min_{k\le j \le p} z_j$, so $\Pi_{\ell, k}-\Pi_{\ell, k-1}=0$. Thus
    \begin{align*}
        \sum_{k : s_k = -1} \pi_{\ell, k}(s)
        &= \sum_{k=1}^p (\Pi_{\ell, k} - \Pi_{\ell,k-1}) \\
        &= \Pi_{\ell, p} - \Pi_{\ell, 0} \\
        &= \min\{\ell, z_p - \varphi\} \\
        &\le \ell,
    \end{align*}
    completing the proof. 
\end{proof}

\subsection{The $\ell$-value}
Rather than fixing the nominal level~$\ell$ in advance and reporting only which variables are selected, it is more informative to report a measure of statistical significance for each variable.
To this end, define the $\ell$-value of variable~$j\in [p]$ as the smallest level at which OSL selects variable~$j$:
\begin{align}
    \hat\ell_j := \inf\left\{\ell : j \in \mathcal{R}_\ell^\mathrm{OSL}\right\},
\end{align}
where $\inf\varnothing = +\infty$. Here, the same random offset~$U$ is shared across nominal levels~$\ell$.

\begin{theorem}\label{thm:iso-representation} For any $k$ such that $S_k = +1$, we have
    \begin{align}\label{eq:minmax}
        \hat\ell_{\sigma(k)} 
        &= \min_{k\le d\le p} \max_{0\le g< k} \frac{N_d-N_g + U}{P_d - P_g} \\
        \label{eq:maxmin}
        &= \max_{0\le g< k}\min_{k\le d\le p} \frac{N_d-N_g + U}{P_d - P_g}
    \end{align}
    Moreover, the rejection sets of the OSL procedure are recovered by 
    \[\mathcal{R}_\ell^{\mathrm{OSL}} = \{j : \hat\ell_j < \ell\}.\] 
\end{theorem}

\begin{proof}
    Fix $k$ such that $S_k = +1$. Since $P_d - P_g > 0$ whenever $g<k\le d$, 
    \begin{align*}
        k\le K_\ell 
        &\iff \min_{0\le g < k}Z_g > \min_{k\le d\le p} Z_d+U \\
        &\iff \text{there exists } d\ge k \text{ such that, for every } g<k, \quad \ell(P_d-P_g) > N_d-N_g+U\\
        &\iff \ell > \min_{k\le d\le p} \max_{0\le g< k} \frac{N_d-N_g + U}{P_d - P_g} \\
        &\iff \ell > \max_{0\le g< k}\min_{k\le d\le p} \frac{N_d-N_g + U}{P_d - P_g}.
    \end{align*}
    Since $\sigma(k)\in \mathcal{R}_\ell^{\mathrm{OSL}}$ is equivalent to $k\le K_\ell$ and $S_k=+1$, the result follows.
\end{proof}

\paragraph{Comparison with knockoff $q$-values.} For comparison, the $q$-value \citep{storey2002direct} associated with the BC procedure \citep{he2021identification} is given, for any $k$ such that $S_k=+1$, by
\begin{align}
    \hat{q}_{\sigma(k)}^{\mathrm{BC}} = \min_{d\ge k} \frac{N_d+1}{P_d}. 
\end{align}
The expression for the BC $q$-values differs from \eqref{eq:minmax} in two ways. 
First, the offset $U$ is pinned at $+1$; second, the maximization over $g=0,\ldots,k-1$ is dropped, fixing $g=0$ such that $N_g=P_g=0$. 
The maximization over~$g$ is the more substantive difference. 
A small ratio of negative to positive signs over the entire tail need not imply a small ratio in the vicinity of the cutoff. 
To obtain a small $\ell$-value, the ratio must remain small even when the most extreme statistics are excluded from the calculation.

In particular, the $\ell$-value is invariant to prepending additional positive steps to the start of the lattice path.
By contrast, the $q$-values of all the original variables can be made arbitrarily small by prepending sufficiently many positive steps.
This is essentially the form of~ ``cheating with FDR'' first described by \citet{finner2001false}.
The max-min representation \eqref{eq:maxmin} expresses the $\ell$-value as the largest of the minimum $q$-values (with offset $U$ in place of one) obtained by successively discarding the most extreme statistics, up to but not including the variable in question.

\paragraph{Comparison with isotonic regression.} The formula~\eqref{eq:minmax} for the $\ell$-value is reminiscent of the classical min-max characterization of isotonic regression. 
Indeed, consider applying isotonic regression of the indicators of nonpositive signs,
\[
\hat\theta = \argmin_{0\le\theta_1\le\cdots\le\theta_p\le 1} \sum_{k=1}^p\left(1\{W_{\sigma(k)}\le 0\} - \theta_k\right)^2.
\]
By the min-max formula for isotonic regression \citep[see, e.g.,][]{rdw1988order}, 
\[
\hat\theta_k = \min_{k\le d\le p}\max_{0\le g<k}\frac{N_d-N_g}{d-g}.
\]
By the monotone transformation $\vartheta \mapsto \frac{\vartheta}{1-\vartheta}$, 
\[
\frac{\hat\theta_k}{1-\hat\theta_k} = \min_{k\le d\le p}\max_{0\le g<k}\frac{N_d-N_g}{P_d-P_g}.
\]
Thus, pinning $U=0$ in~\eqref{eq:minmax} recovers the fitted odds from isotonic regression of the knockoff signs on their ranks.
Geometrically, these odds are given by the slopes of the greatest convex minorant of the lattice path in \Cref{fig:geometry}.

The isotonic fit pools neighboring statistics to estimate the local ratio of negative to positive signs, subject to the constraint that the ratio increases as the evidence against the null weakens.
Monotonicity constraints are common in the estimation of local false discovery rates \citep{langaas2005estimating,strimmer2008unified,soloff2024edge}. 
The use of isotonic regression here is also closely related to post-hoc calibration of binary classifiers \citep{zadrozny2002transforming,niculescu2005predicting}, except that the true class labels are unavailable and the negative signs serve as a proxy for the null positive signs. 

\begin{remark}\label[remark]{rmk:calibration}
    The $\ell$-values may be said to be (conservatively) \emph{boundary calibrated} in the following sense: for fixed $\ell\in(0,1)$, the variable~$j\in[p]$ with $\hat\ell_j$ closest to~$\ell$ without going over is null with probability at most $\ell$. (In the event of ties, take the last variable $j$ in the ordered list such that $\hat\ell_j < \ell$, if any exist.)
\end{remark}

This property follows immediately from \Cref{thm:main}.
It differs from the conventional notion of binned calibration error for probabilistic forecasts, which concerns the frequency of nulls among all variables near a given score. 
Boundary calibration instead concerns the reliability of a single variable identified at each nominal level.
The ``closest without going over'' condition accommodates the possibility that no variable attains a score below the nominal level, in which case no error is incurred.
The results of the simulation study in \Cref{sec:simulation} include an example of a reliability diagram assessing this notion of boundary calibration.

\subsection{Decision-theoretic interpretation}

The choice of nominal level~$\ell$ in the OSL procedure can be motivated by a decision-theoretic formulation of the knockoff filtering problem, drawing upon the formulation of multiple testing as a compound classification problem \citep{sun2007oracle,genovese2002operating,genovese2004stochastic}.
Suppose a scientist derives a benefit of~$b$ for each true discovery and incurs a cost of~$c$ for each false discovery. 
Let $V_0 = 0$ and
\[
V_k = \sum_{r=1}^k 1\{S_r=+1, \sigma(r)\in \mathcal{H}_0\}
\]
denote the number of false discoveries among the~$P_k$ variables in~$\mathcal{R}(k)$.
Setting $\ell = \frac{b}{b+c}$, the scientist's loss is, up to a positive multiplicative constant,
\[
L(k) = (1-\ell)V_k - \ell (P_k-V_k) = V_k - \ell P_k.
\]
With knowledge of the identities of the null variables $\mathcal{H}_0$, a scientist restricted to thresholding the $W$-statistics could choose a cutoff rank to minimize the loss $L(k)$.
A key idea underlying both the BC and OSL procedures is to use the number of negative statistics~$N_k$ as a proxy for the number of false discoveries~$V_k$.
Write $N_k = N_k^0+N_k^1$, where $N_k^0$ and $N_k^1$ count the number of null and nonnull negative statistics, respectively, among the top $k$ ranks. 
By the coin-flip property, the discrete processes $(V_k)_{k=0}^p$ and $(N_k^0)_{k=0}^p$ are equal in distribution.
The observable count~$N_k$ thus serves as a conservative proxy for~$V_k$.
The OSL procedure takes a near-minimizer of the proxy loss $Z_k = N_k - \ell P_k$, employing randomization to ensure finite-sample bFDR control. 
The following result bounds the regret incurred by (nearly) minimizing the proxy loss.

\begin{theorem}\label{thm:regret} Fix $\ell\in (0,1)$. Under \Cref{prop-symmetry}, the OSL procedure satisfies
    \begin{align}\label{eq:regret}
        \mathbb{E}\left[L(K_\ell) - \min_k L(k) \,\Big|\, \mathcal{G}\right] \le \frac{1}{2} + 2\sqrt{p_0} + N_p^1,
    \end{align}
    where $\mathcal{G} = \sigma\left((|W_j|)_{j=1}^p, (W_j)_{j\not\in \mathcal{H}_0}\right)$, $p_0 = |\mathcal{H}_0|$ and $N_p^1 = \sum_{j=1}^p 1\{W_j < 0, j\not\in \mathcal{H}_0\}$.
\end{theorem}

The benchmark in the above regret bound is the minimum realized loss, rather than the minimum expected loss typically used in empirical Bayes and compound decision theory.
In particular, the oracle gets to choose a cutoff separately for each realization of the~$W$-statistics.
Even relative to this stronger benchmark, the expected regret is $O(p^{1/2})$ under the \emph{zero assumption}, where all nonnull $W$-statistics are positive almost surely. More generally, the expected regret is sublinear whenever $\mathbb{E}[N_p^1] = o(p)$.

\begin{proof}[Proof of \Cref{thm:regret}]
    Write $M_k=N_k^0-V_k$. Note that $Z_k - L(k) = N_k - V_k = M_k + N_k^1$. If $k^* \in \argmin_k L(k)$,
    \begin{align*}
        L(K_\ell) - \min_k L(k)
        &= (L(K_\ell) - Z_{K_\ell}) + (Z_{K_\ell} - Z_{k^*}) + (Z_{k^*} - L(k^*)) \\
        &\le (V_{K_\ell} - N_{K_\ell}) + U + (N_{k^*} - V_{k^*}) \\
        &\le U + M_{k^*} - M_{K_\ell} + (N_{k^*}^1 - N_{K_\ell}^1) \\
        &\le U + \max_kM_{k} - \min_k M_{k} + N_{p}^1 
    \end{align*}
    Conditional on $\mathcal{G}$, by \Cref{prop-symmetry}, the process $(M_k)_{k=0}^p$ is a simple random walk on the null ranks and constant on the nonnull ranks, so 
    \[
    \mathbb{E}\left[\max_k M_k - \min_k M_k \,\Big|\, \mathcal{G}\right] = 2\mathbb{E}\left[\max_k M_k \,\Big|\, \mathcal{G}\right] \le 2\sqrt{p_0}.
    \]
    Taking expectations and noting $\mathbb{E}[U\mid \mathcal{G}] = 1/2$ completes the proof.
\end{proof}

The three terms in the regret bound~\eqref{eq:regret} arise from the random offset~$U$, the discrepancy between positive and negative null counts, and the contamination of the negative statistics by nonnull variables. 
The randomization needed for bFDR control adds only $\frac{1}{2}$ to the regret bound, regardless of the number of variables.
The bounds on the other terms can be quite crude. 
For example, if $k^*$ is close to $K_\ell$, the change $M_{k^*} - M_{K_\ell}$ may be much smaller than the range $\max_k M_k - \min_k M_k$ of the entire walk.
However, the square-root dependence on~$p_0$ and the linear dependence on~$N_p^1$ are both sharp in the worst case.

%% file: src/ebayes.tex
\section{Empirical Bayes setting}\label{sec:EB}

Further insight into the OSL procedure comes from considering a stylized model for the knockoff $W$-statistics. Suppose that $(H_j,W_j),j=1,\ldots,p,$ are i.i.d. draws from a two-groups model,
\begin{align*}
    H_j&\stackrel{\text{i.i.d.}}{\sim} \text{Bern}(1-\pi_0), \\
    W_j\mid H_j = h&\stackrel{\text{ind.}}{\sim} f_h,
\end{align*}
where $f_0,f_1$ are densities on $\mathbb{R}$ and $f_0$ is symmetric about $0$. The marginal density of the $W$-statistics is the two-component mixture \[f = \pi_0 f_0 + (1-\pi_0)f_1.\]
Two familiar quantities in the empirical Bayes testing literature are the (tail-area) false discovery rate and the local false discovery rate \citep{efron2001empirical,efron2002empirical}
\begin{align*}
    \mathrm{Fdr}(w) &= \mathbb{P}\left\{H_j = 0\mid W_j\ge w\right\} = \frac{\pi_0\overline{F}_0(w)}{\overline{F}(w)}, \\
    \mathrm{lfdr}(w) &= \mathbb{P}\left\{H_j = 0\mid W_j= w\right\} = \frac{\pi_0f_0(w)}{f(w)},
\end{align*}
where $\overline{F}_0$ and $\overline{F}$ are the null and marginal complementary cdfs, respectively. 
Although both quantities admit a conditional probability interpretation, the tail-area $\mathrm{Fdr}$ is somewhat peculiar from a Bayesian perspective.
It conditions on the event $W_j\ge w$ when the actual value of $W_j = w$ is available.
From an empirical Bayes perspective, there is little conceptual justification for discarding this information when assessing the reliability of an individual discovery.
\citet{efron2001empirical} note, however, that the tail-area Fdr has the advantage of being easier to estimate.

The symmetry of the null distribution gives rise to identifiable upper bounds on both quantities \citep{xiang2026estimating}. For any $w > 0$,
\[
\mathrm{Fdr}(w) \le \frac{F(-w)}{\overline{F}(w)},
\]
and
\[
\mathrm{lfdr}(w) \le \frac{f(-w)}{f(w)} =: \mathrm{clar}(w),
\]
where $\mathrm{clar}$ stands for \textit{complement of the local activity rate} \citep{xiang2026estimating,xiang2026interpretation,mccullagh2018statistical}. The two bounds differ from their targets only through the contribution of negative nonnull statistics. In particular, if nonnull statistics have positive $W_j$ almost surely, the inequalities in the previous two displays become equalities.
The standard knockoff filter uses an empirical version of the tail ratio $F(-w)/\overline{F}(w)$ to set the BC threshold. 
The OSL procedure essentially uses a nonparametric estimator of an isotonized version of the $\mathrm{clar}$.
This can be seen by looking at the population version of the OSL procedure.

\paragraph{Population interpretation of the OSL procedure.} Let $F_p$ denote the empirical cdf of the $W$-statistics. 
Up to the random offset, the OSL procedure minimizes the empirical objective
\[
G_p(w) = F_p(-w) - \ell\overline{F}_p(w), \qquad w\in (0,+\infty].
\]
The population counterpart of the OSL objective is
\[
G(w) = F(-w) - \ell\overline{F}(w), \qquad w\in (0,+\infty].
\]
Consider the population analogue of the lattice path in \Cref{fig:geometry}, tracing the path $(\overline{F}(w), F(w))$ for $w\in (0,+\infty]$.
The slope of this path at $(\overline{F}(w), F(w))$ is $\mathrm{clar}(w)$.
The minimizer of the population objective $G(w)$ corresponds to where the support line of slope $\ell$ touches the path. 
The slopes of the greatest convex minorant of this path give the nonincreasing isotonic regression of the sign classification ratio $\mathrm{clar}$ with respect to the measure $f(w)\text{d}w$, denoted by $\mathrm{clar}^\downarrow$. 
Thus, the population version of the OSL procedure thresholds the isotonized sign classification ratio at level $\ell$.
In particular, when the sign classification ratio is decreasing, the population version of the OSL procedure selects variables whose sign classification ratios do not exceed~$\ell$. 
The procedure achieves this without directly estimating either of the densities $f(w)$ or $f(-w)$.

This population calculation suggests a connection between the OSL procedure and thresholding the clar. 
The following result establishes a finite-sample version of this connection.

\begin{theorem}\label{thm:clar}
    Suppose $(W_i)_{i=1}^m$ are i.i.d. with density $f$. Let $\omega_\ell = |W_{\sigma(K_\ell)}|$ denote the threshold of the OSL procedure at level $\ell\in(0,1)$. Then
    \begin{align}\label{eq:clar-control}
        \mathbb{E}\left[\mathrm{clar}(\omega_\ell)1\{\omega_\ell < +\infty\}\right] \le \ell.
    \end{align}
    If, additionally, $(H_i, W_i)$ are i.i.d. from a two-groups model with a symmetric null density, then
    \begin{align}\label{eq:lfdr-control}
        \mathbb{E}\left[\mathrm{lfdr}(\omega_\ell)1\{\omega_\ell < +\infty\}\right] \le \ell.
    \end{align}
    Finally, if either $\mathrm{lfdr}$ or $\mathrm{clar}$ is nonincreasing, then
    \begin{align}\label{eq:max-lfdr-control}
        \mathbb{E}\left[\max_{j\in \mathcal{R}_\ell^{\textnormal{OSL}}} \mathrm{lfdr}(W_j)\right]\le \ell.
    \end{align}
\end{theorem}

The first inequality is of interest in that it makes no reference to a two-groups model: the sign classification ratio is a functional of the marginal distribution of the $W$-statistics.
Within the two-groups model, the quantity in the intermediate result \eqref{eq:lfdr-control} is precisely the bFDR, so this intermediate result follows from \Cref{thm:main}.
The last inequality gives a particularly appealing interpretation of the OSL guarantee in the empirical Bayes setting. 
Rather than controlling the posterior null probability only at the boundary selection, the OSL procedure controls the expected worst-case posterior null probability.

\begin{proof}[Proof of \Cref{thm:clar}]
    Since the boundary discovery is unique and $S_{K_\ell}=+1$ whenever $K_\ell > 0$,
    \[
    \mathbb{E}\left[\mathrm{clar}(\omega_\ell)1\{\omega_\ell < +\infty\}\right] 
    = \mathbb{E}\left[\sum_{k=1}^p \mathrm{clar}(|W_{\sigma(k)}|)1\{S_k=+1, K_\ell = k\}\right].
    \]
    For the $k$th term in the sum, we will condition on $\mathcal{G}_{-k} = \sigma\left((|W_j|)_{j=1}^p, (W_j)_{j\ne k}\right).$
    Now
    \begin{align*}
        \mathbb{E}\left[\mathrm{clar}(|W_{\sigma(k)}|)1\{K_\ell(S, U) = k\} \mid \mathcal{G}_{-k}\right]
        &= \mathbb{P}\{S_k = +1\mid\mathcal{G}_{-k}\}\mathrm{clar}(|W_{\sigma(k)}|) \pi_{\ell, k}(S) \\
        &= \mathbb{P}\{S_k = -1\mid\mathcal{G}_{-k}\} \pi_{\ell, k}(S) \\
        &= \mathbb{E}\left[1\{S_k = -1\} \pi_{\ell, k}(S)\mid\mathcal{G}_{-k}\right].
    \end{align*}
    Thus, we have shown
    \[
    \mathbb{E}\left[\mathrm{clar}(\omega_\ell)1\{\omega_\ell < +\infty\}\right] 
    = \mathbb{E}\left[\sum_{k: S_k=-1}\pi_{\ell, k}(S)\right],
    \]
    so \eqref{eq:clar-control} follows from \Cref{lem:deterministic-lemma}.

    Next, by null symmetry, $\mathrm{lfdr}(w) = \frac{\pi_0f_0(w)}{f(w)} = \frac{\pi_0f_0(-w)}{f(w)}\le \mathrm{clar}(w)$, so \eqref{eq:clar-control} implies \eqref{eq:lfdr-control}.

    Finally, if $\mathrm{lfdr}$ is nonincreasing, then since each $j\in \mathcal{R}_\ell$ satisfies $W_j\ge \omega_\ell > 0$, 
    \[
    \max_{j\in \mathcal{R}_\ell} \mathrm{lfdr}(W_j) = \mathrm{lfdr}(\omega_\ell)1\{\omega_\ell < +\infty\},
    \]
    in which case, \eqref{eq:lfdr-control} implies \eqref{eq:max-lfdr-control}.
    If instead $\mathrm{clar}$ is nonincreasing,
    \[
    \max_{j\in \mathcal{R}_\ell} \mathrm{lfdr}(W_j) \le \max_{j\in \mathcal{R}_\ell} \mathrm{clar}(W_j) = \mathrm{clar}(\omega_\ell)1\{\omega_\ell < +\infty\},
    \]
    in which case, \eqref{eq:clar-control} implies \eqref{eq:max-lfdr-control}.
\end{proof}

In concurrent work, \citet{xiang2026clar} develop a \emph{deterministic} algorithm, related to OSL, that, under a shape-constraint on the two-groups model, achieves the same clar control guarantee as in \cref{eq:clar-control}. 

%% file: src/simulations.tex
\section{Numerical experiments}
\label{sec:experiments}

The numerical experiments below compare the standard and local knockoff filters, both as selection procedures and as methods for assigning significance scores to individual variables.
\Cref{sec:simulation} considers simulated data in a stylized model for the $W$-statistics, whereas \Cref{sec:hiv} revisits the HIV drug resistance data analyzed by \citet{barber2015controlling}.

\subsection{Simulation study}
\label{sec:simulation}

The following simulation study aims to illustrate two implications of targeting bFDR control instead of FDR control in the knockoffs model.
First, as the separation between signal and noise increases, the BC procedure exhausts its error budget on discoveries that are increasingly likely to be null.
Second, although BC and OSL both select variables by thresholding the same $W$-statistics, OSL can exhibit superior average-case operating characteristics across a range of signal strengths.

\begin{figure}[!p]
    \centering
    \includegraphics{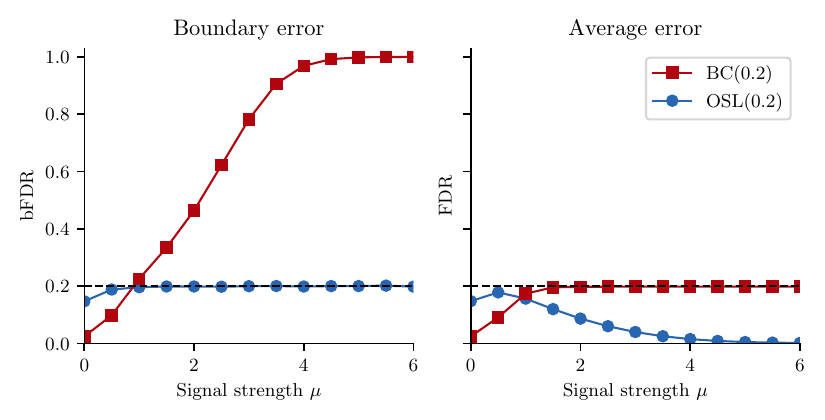}
    \caption{\textit{Comparison of the standard and local knockoff filters on simulated data.} Each experiment consists of $750$ null statistics $W_j \sim \mathcal{N}(0,1)$ and $250$ nonnull statistics $W_j \sim \mathcal{N}(\mu,1)$, drawn independently. 
    Each scenario (choice of alternative $\mu \in \{0, .5, 1,\ldots, 5.5, 6\}$) averages over $10^5$ repetitions.
    \textbf{Above:} bFDR (left) and FDR (right) of the BC and OSL procedures at nominal levels $q=\ell = 0.2$, as a function of the signal strength. 
    \textbf{Below:} Boundary reliability (left) and ROC curves (right) for the BC $q$-values and OSL $\ell$-values, assessing average performance across the different scenarios. The boundary reliability plot shows the bFDR incurred by thresholding the scores at a common nominal level across scenarios. The ROC curves trace the true and false positive rates among variables with $W_j > 0$ as the score threshold varies, pooling across scenarios. The dashed ROC curve traces the Pareto frontier attainable with knowledge of the signal strength $\mu$.}
    \includegraphics{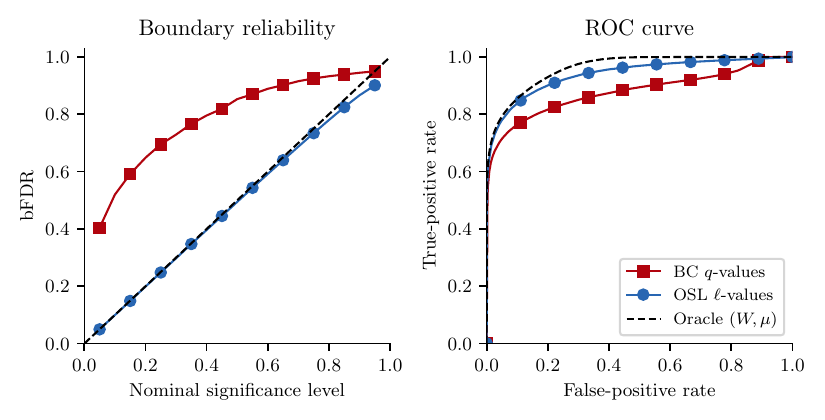}
    \label{fig:simulations}
\end{figure} 

Each run of the simulation generates $p=1000$ independent\footnote{Although knockoff $W$-statistics are typically dependent in applications, the independence assumption here serves to isolate the effects of the selection rule from those of the knockoff construction.} $W$-statistics, drawn according to 
\[
W_j \sim \begin{cases}
    \mathcal{N}(0,1), & j\in  \mathcal{H}_0, \\
    \mathcal{N}(\mu,1), & j\not\in  \mathcal{H}_0,
\end{cases}
\]
with $750$ null and $250$ nonnull variables. The signal strength $\mu$ varies from $0$ to $6$ in increments of $0.5$.

\paragraph{Illustrating the prospector's fallacy in the knockoffs setting.} 
The top panels of \Cref{fig:simulations} compare the BC and OSL procedures, both run at nominal level $q=\ell = 0.2$. 
As the signal strength increases, the FDR of BC remains close to $0.2$, while its bFDR approaches one.
At $\mu=4$, for instance, BC indeed controls the FDR at $0.2$, yet its last selection is null $96.9\%$ of the time. 
By contrast, the bFDR of OSL remains close to $0.2$ as the signal strength increases, while its FDR decreases to nearly zero.
Strong separation between signal and noise ought to make variable selection easier, but it is in these settings that exhausting the FDR budget leads to the most gratuitous false discoveries for the BC procedure. 

\paragraph{Calibration and operating characteristics across experiments.}
Since BC and OSL threshold the same $W$-statistics, it might appear that there is little to be gained by switching from one procedure to the other, provided the nominal level is chosen judiciously. 
But with a single nominal level to be used across a range of problems, what matters is not just the order in which variables enter the rejection set, but the nominal level in which they enter.

The bottom left panel of \Cref{fig:simulations} concerns the boundary calibration of the $q$-values and $\ell$-values. 
The bFDR, averaged over the $13$ values of $\mu$, is plotted against the nominal level. The $\ell$-values are conservatively calibrated in the sense of \Cref{rmk:calibration} and very close to exact for small values of $\ell$.
The $q$-values, by contrast, dramatically understate the boundary error rate, especially at small nominal levels.
For example, on average across experiments, the largest $q$-value below $0.1$ turned out to be null over $50\%$ of the time. 
Although $q$-values were designed with a different error criterion in mind, a scientist presented with a $q$-value of $0.1$ might reasonably take it to indicate a controlled probability of a false discovery for the variable in question.

The bottom right panel of \Cref{fig:simulations} compares the aggregate operating characteristics of the $q$-values and $\ell$-values across the~$13$ simulation scenarios. 
Each point on the ROC curve corresponds to a fixed nominal level, with the true and false positive rates calculated by pooling the positive $W$-statistics across all~$13$ scenarios.
For reference, the dashed curve gives the Pareto frontier attainable by a classifier based on $W_j$ and $\mu$. At a false positive rate of $5\%$, for example, the true positive rates for $q$-values, $\ell$-values, and the oracle are $71.4\%$, $78.0\%$, and $79.2\%$, respectively. 
The corresponding AUCs are $87.9\%$, $93.9\%$, and $96.1\%$, respectively.
Despite thresholding the same $W$-statistics, the local knockoff filter achieves a considerably better tradeoff between false negatives and false positives across a collection of heterogeneous problem settings.

\begin{figure}[t]
    \centering
    \includegraphics{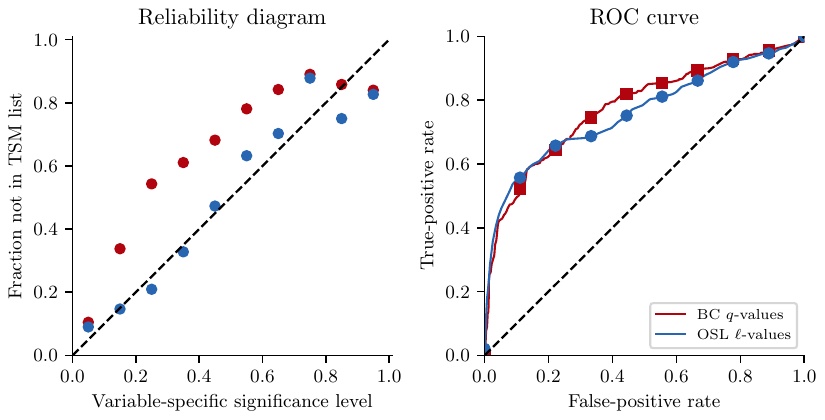}
    \caption{\textit{Comparison of the standard and local knockoff filters on the HIV drug resistance data.} Mutations on the treatment-selected mutation (TSM) list serve as a proxy for the ground-truth. Reliability diagram (left) and ROC curves (right) for the BC $q$-values and OSL $\ell$-values, assessing average performance across the different drugs. Reliability diagram for the $q$-values and $\ell$-values, partitioning the scores into ten bins and plotting the fraction of mutations absent from the TSM list within each bin. ROC curves obtained by thresholding the significance scores at a common nominal level across drugs. Both panels restrict attention to mutations with positive $W$-statistics and pool the results across drugs.}
    \label{fig:hiv-result}
\end{figure}

\subsection{HIV drug resistance data}
\label{sec:hiv}

The HIV drug resistance data \citep{rhee2006genotypic} first analyzed using knockoffs by \citet{barber2015controlling} provide an opportunity to compare $q$-values and $\ell$-values in a realistic application. 
The variable selection problem is to identify mutations in the HIV genome associated with resistance to individual antiretroviral drugs. 
Although the true null hypotheses are unknown, lists of treatment-selected mutations (TSMs), compiled from studies of antiretroviral treatment \citep{rhee2005hiv}, provide a proxy for the ground truth against which to assess the significance scores.

\Cref{fig:hiv-result} compares the calibration and operating characteristics of the standard and local knockoff filters, pooling results across drugs. 
In contrast to the boundary calibration plot in \Cref{fig:simulations}, the reliability diagram here concerns the more conventional notion of calibration: the scores are partitioned into bins, and the fraction of variables not on the TSM list is calculated within each bin. 
The agreement between the $\ell$-values and the empirical frequencies is surprisingly good, especially for smaller $\ell$-values. 
The $q$-values, by contrast, tend to understate the actual frequency of nulls for most of the range of significance levels.
For example, among mutations with $q$-values near $0.25$, more than half are absent from the TSM list.

The ROC curves in the right panel of \Cref{fig:hiv-result} are similar overall, with a tiny advantage for $\ell$-values at small false positive rates and a bigger advantage for $q$-values for larger false positive rates. 
In this example, the considerable improvement in calibration comes at relatively little cost in terms of operating characteristics. 
The similarity of the two ROC curves may be attributable in part to the smaller degree of heterogeneity across drugs than across the scenarios in the simulation study.

%% file: src/discussion.tex
\section{Conclusion}\label{sec:discussion}

In the classical multiple testing problem based on $p$-values, controlling the bFDR seemingly comes at the price of stronger assumptions than those needed to control the FDR.
This paper establishes that, in the knockoffs setting, there is no such price to pay. 
The same coin-flip property that allows BC to control the average error among the selected variables allows OSL to control the error rate at the selection boundary.
None of the considerable flexibility afforded by the knockoffs framework is lost in moving from FDR to bFDR control.
Any existing knockoff analysis can adopt OSL by replacing only the final thresholding step.

Knockoffs aside, the substantial miscalibration of $q$-values suggests there is something \emph{importantly wrong} with the continued use of FDR as a standard of evidence.
\citet{cohen1994earth} made an analogous point about significance testing (equivalently, using $p$-values as the standard of evidence for decision-making):
\begin{quote}
    What's wrong with [significance testing]? Well, among many other things, it does not tell us what we want to know, and we so much want to know what we want to know that, out of desperation, we nevertheless believe that it does!
    What we want to know is ``Given these data, what is the probability that $H_0$ is true?'' But as most of us know, what [significance testing] tells us is ``Given that $H_0$ is true, what is the probability of these (or more extreme) data?'' These are not the same, as has been pointed out many times over the years...
\end{quote}
Tail-area false discovery rates answer an intermediate, still unsatisfactory question: ``given these (or more extreme) data, what is the probability that $H_0$ is true?''
The local false discovery rate has been around since \citet{efron2001empirical}, but its adoption as a standard of evidence has arguably been hindered by the lack of finite-sample frequentist guarantees.
Boundary FDR control provides one such guarantee.
By developing closer connections between multiple testing and supervised learning, of the kind knockoffs already exploit, we come considerably closer to answering the question Cohen says we so desperately want to know, without abandoning rigorous frequentist guarantees.

%% file: src/acks.tex
This work was supported by the National Science Foundation under grant DMS 2610643. 
I am indebted to Will Fithian, Daniel Xiang, and Asaf Weinstein for our earlier collaborative efforts on this problem, which greatly informed the development of the present work. 
I also thank Daniel Xiang and Asaf Weinstein for their feedback on the manuscript.
I am grateful to Rina Foygel Barber, Nikos Ignatiadis, Aaditya Ramdas, and Matthew Stephens for insightful discussions in the early stages of this project.
Generative AI assisted with implementing the numerical experiments, simplifying proofs and notation, and editing the manuscript.